\documentclass[11pt]{article}
\usepackage[margin=1.1in]{geometry}
\usepackage{amsmath,amssymb,amsthm,booktabs,graphicx,hyperref}
\hypersetup{hidelinks}
\newtheorem{theorem}{Theorem}[section]
\newtheorem{lemma}[theorem]{Lemma}
\newtheorem{proposition}[theorem]{Proposition}
\newtheorem{corollary}[theorem]{Corollary}
\theoremstyle{remark}\newtheorem{remark}[theorem]{Remark}
\numberwithin{equation}{section}
\newcommand{\cE}{\mathcal E}
\allowdisplaybreaks
\title{Concavity, Inflection Points, and Asymptotic Geometry\\ of Chebyshev Lebesgue Functions%
}
\author{Anatoly Eydelzon\\[2pt] \small The University of Texas at Dallas\\[-1pt] \small \texttt{anatoly@utdallas.edu}}
\date{}
\begin{document}
\maketitle
\begin{center}\begin{minipage}{.8\linewidth}\centering\itshape
To the memory of Lev Brutman, who asked the question.
\end{minipage}\end{center}

\begin{abstract}
In 1974 Neuman claimed that the Lebesgue function of polynomial interpolation is strictly concave between adjacent nodes. Brutman gave a counterexample with special nodes and asked whether concavity can fail for the Chebyshev nodes. The author's thesis (2000) proved that it does. Here we determine how often. For $n$ Chebyshev nodes of the first kind the Lebesgue function is concave between all adjacent nodes exactly when $n\le36$, and the number of intervals on which it is not concave is $(12/\pi^2)\log n+O(1)$. For nodes of the second kind the number is $(6/\pi)\sqrt n+(3/\pi^2)\log n+O(1)$. For the Chebyshev--Lobatto nodes concavity always holds. For the first kind we also locate the inflection points: the lengths of the convex parts, multiplied by $n^2$, have an asymptotically linear profile in the interval index, are asymptotically uniformly distributed on $[0,1]$, and have sum $(6/\pi^2)\log n+O(1)$. The proofs reduce one-sided second derivatives at the nodes to finite cotangent sums; the threshold $36$ also uses a finite computation in interval arithmetic.
\end{abstract}

\section{Introduction}
\subsection{The question}
Let $x_1>x_2>\dots>x_n$ be distinct real nodes, $\ell_1,\dots,\ell_n$ the fundamental polynomials of Lagrange interpolation, $\ell_i(x_j)=\delta_{ij}$, and
\[\lambda_n(x)=\sum_{m=1}^n|\ell_m(x)|\]
the Lebesgue function. On each interval $I_k=[x_{k+1},x_k]$ no $\ell_m$ changes sign, so $\lambda_n$ coincides there with a polynomial $p_k$. In 1974 Neuman \cite{neuman} claimed that $\lambda_n$ is strictly concave on every $I_k$, for every system of nodes. Brutman (see \cite{brutman97}) showed that this is false: for the nodes $\{-1,-a,0,a,1\}$ with $a<0.45$ the second derivative is positive on $(a,1)$ near $a$.

That example uses specially chosen nodes. Brutman then asked the author, at that time his student, whether convexity could be proved anywhere for the Chebyshev nodes. The author's thesis \cite[Chapter 4, pp.~64--81]{thesis} answered this. It contains an explicit formula for the one-sided second derivatives of $\lambda_n$ at the Chebyshev nodes, a proof that concavity fails on the outermost intervals for all sufficiently large $n$, the numerical observation that this first happens at $n=37$, and the bound $2+(12/\pi)\log n$ for the number of intervals on which concavity fails. To the author's knowledge these results were not published in a journal. The thesis chapter is reproduced in the appendix of the first version of the preprint \cite{preprint}.

Recently Bia\l as-Cie\.z, De Marchi and Suder took up the question independently in \cite[Section~2.2]{bds}. They observed convexity numerically for Chebyshev nodes of the first and second kinds, tabulated the polynomial degrees at which it first appears on successive intervals, and asked whether it also occurs for the optimal nodes. The formulas below reproduce both of their tables, and the asymptotic results describe how the tabulated degrees grow.

\subsection{Results}
All intervals are between adjacent nodes; the parts of $[-1,1]$ outside the nodes are not considered. We say that concavity \emph{fails} on $I_k$ if $p_k''>0$ somewhere in $I_k$. Logarithms are natural.

\begin{theorem}[First kind]\label{A}
Let $N(n)$ be the number of intervals on which concavity fails for the nodes $\cos\frac{(2k-1)\pi}{2n}$, $1\le k\le n$, $n\ge3$.
\begin{enumerate}
\item[(a)] $N(n)=0$ if and only if $n\le36$.
\item[(b)] $N(n)=\dfrac{12}{\pi^2}\log n+O(1)$.
\item[(c)] For large $n$ the intervals on which concavity fails are consecutive at each end of the node set. Each contains exactly one inflection point, and its convex part is adjacent to the node farther from the endpoint $\pm1$.
\item[(d)] The total length $B(n)$ of the convex parts satisfies $n^2B(n)=\dfrac6{\pi^2}\log n+O(1)$.
\end{enumerate}
\end{theorem}

\begin{theorem}[Lobatto nodes]\label{B}
For the nodes $\cos\frac{p\pi}\nu$, $0\le p\le\nu$, $\nu\ge2$, the Lebesgue function is strictly concave on every interval between adjacent nodes.
\end{theorem}

\begin{theorem}[Second kind]\label{C}
For the zeros of the Chebyshev polynomial $U_n$ let $N_U(n)$ be the number of intervals on which concavity fails. Then
\[N_U(n)=\frac6\pi\sqrt n+\frac3{\pi^2}\log n+O(1).\] For large $n$ these intervals are consecutive at each end, and each contains exactly one inflection point.
\end{theorem}

In summary, let $N_T(n)=N(n)$, $N_L(n)$ and $N_U(n)$ be the numbers of intervals on which concavity fails for $n$ nodes of the first kind, $n$ Lobatto nodes and $n$ nodes of the second kind. Then
\begin{equation}\label{summary}
\begin{aligned}
N_T(n)&=\frac{12}{\pi^2}\log n+O(1),\\
N_L(n)&=0,\\
N_U(n)&=\frac6\pi\sqrt n+\frac3{\pi^2}\log n+O(1).
\end{aligned}
\end{equation}

Part (a) of Theorem~\ref{A} is computer-assisted: a finite number of signs is certified in interval arithmetic. All other statements are proved without computation, except that the proof of Theorem~\ref{B} uses the values of eight explicit rational combinations of $1$ and $\pi^{-2}$.

Section~\ref{prelim} contains three elementary lemmas. Sections~\ref{firstkind}--\ref{shape} treat the first kind, Section~\ref{lobatto} the Lobatto nodes, and Section~\ref{second} the second kind. Section~\ref{optimal} contains remarks on extended Chebyshev and optimal nodes.

\section{Preliminaries}\label{prelim}
\subsection{Inflection points are controlled by the endpoints}
Since $\sum_m\ell_m\equiv1$, we have $\lambda_n\ge1$, with equality at the nodes. A second derivative at an endpoint of $I_k$ always means that of $p_k$.

\begin{lemma}\label{geom}
Let $n\ge3$ and let the nodes be arbitrary distinct real numbers. Then $p_k$ has exactly one critical point $\tau_k$ in $I_k$, and $p_k''(\tau_k)<0$. On each side of $\tau_k$ the polynomial $p_k''$ has at most one zero in $I_k$; there is one in the open part between $\tau_k$ and an endpoint if and only if $p_k''>0$ at that endpoint, and it is then a simple zero. In particular, concavity fails on $I_k$ if and only if $p_k''>0$ at one of its endpoints.
\end{lemma}
\begin{proof}
\emph{Step 1: values at the nodes.} The sign of $\ell_m$ on the interior of $I_k$ is $(-1)^{k-m}$ for $m\le k$ and $(-1)^{m-k-1}$ for $m\ge k+1$. Hence $p_k(x_m)$ equals these signs: the values of $p_k$ at the nodes are $\pm1$ and alternate, except that both values at the ends of $I_k$ are $+1$. Since $n\ge3$, at least one $\ell_m$ is negative inside $I_k$. As $\sum\ell_m=1$, this gives $p_k=\sum|\ell_m|>1$ inside $I_k$.

\emph{Step 2: the zeros of $p_k$.} Let $d=\deg p_k\le n-1$. In each of the $n-2$ intervals between adjacent nodes other than $I_k$ the polynomial $p_k$ changes sign, so it has a zero there. Thus $d\ge n-2$, and at most one further zero remains, counted with multiplicity; it is real, because nonreal zeros come in pairs. This further zero is not in $I_k$, where $p_k\ge1$. It is not in one of the other $n-2$ intervals either: $p_k$ has opposite signs at the ends of such an interval, so it has an odd number of zeros in it, and two is not odd. So the further zero, if there is one, lies outside $[x_n,x_1]$. All $d$ zeros of $p_k$ are therefore real and simple.

\emph{Step 3: the zeros of $p_k'$.} By Rolle's theorem $p_k'$ has a zero strictly between each two consecutive zeros of $p_k$. That gives $d-1=\deg p_k'$ zeros, so these are all the zeros of $p_k'$; they are simple, and there is exactly one in each gap. Since $p_k=1$ at the ends of $I_k$ and $p_k>1$ inside, $p_k$ has a maximum at some interior point $\tau_k$, where $p_k'(\tau_k)=0$. As $I_k$ contains no zero of $p_k$, it lies in one gap between consecutive zeros of $p_k$, namely the gap containing $\tau_k$. So $\tau_k$ is the only critical point in $I_k$. It is a simple zero of $p_k'$ and a maximum of $p_k$, hence $p_k''(\tau_k)<0$.

\emph{Step 4: the zeros of $p_k''$.} Applying Rolle's theorem to $p_k'$ in the same way, we see that $p_k''$ has exactly one zero, which is simple, strictly between each two consecutive zeros of $p_k'$, and no others. Since $\tau_k$ is a zero of $p_k'$ and $I_k$ contains no other, the part of $I_k$ on one side of $\tau_k$ lies between $\tau_k$ and the next zero of $p_k'$, or beyond the last one. So it contains at most one zero of $p_k''$. Starting from the negative value at $\tau_k$, $p_k''$ is positive at the endpoint if and only if it has a (simple) zero strictly before the endpoint. The last statement follows.
\end{proof}

\subsection{Two elementary inequalities}
\begin{lemma}\label{elem}
For $0<t\le\pi/2$,
\begin{equation}\label{csc}
\frac13\le\csc^2t-\frac1{t^2}\le1-\frac4{\pi^2},\qquad
\frac t3\le\frac1t-\cot t\le\Bigl(1-\frac4{\pi^2}\Bigr)t .
\end{equation}
In particular $0\le\cot t\le1/t$ and $t^{-2}-\frac23\le\cot^2t\le t^{-2}$.
\end{lemma}
\begin{proof}
From $\csc^2t=\sum_{k\in\mathbb Z}(t-k\pi)^{-2}$,
\[\psi(t):=\csc^2t-\frac1{t^2}=\sum_{k=1}^\infty\Bigl(\frac1{(k\pi-t)^2}+\frac1{(k\pi+t)^2}\Bigr),\qquad |t|<\pi.\]
Each summand is even and convex, hence increasing on $[0,\pi)$. So $\psi$ increases on $[0,\pi/2]$ from $\psi(0)=2\zeta(2)/\pi^2=\frac13$ to $\psi(\pi/2)=1-4/\pi^2$. Since $\frac{d}{dt}\bigl(\frac1t-\cot t\bigr)=\psi(t)$ and $\frac1t-\cot t\to0$ as $t\to0$, integration gives the second statement. The last ones follow from these and $\cot^2=\csc^2-1$.
\end{proof}

\subsection{Cotangent sums}
For an integer $M\ge2$ and $h=\pi/(2M)$ put
\[P_r=\sum_{q=1}^r\cot(qh),\quad Q_r=\sum_{q=1}^r\cot^2(qh),\quad S_r=\sum_{q=1}^r\csc^2(qh)\qquad(0\le r\le2M-1).\]
\begin{lemma}\label{refl}
For $0\le r\le2M-1$,
\[P_{2M-1-r}=P_r,\quad\  Q_{2M-1-r}=2Q_{M-1}-Q_r,\quad\  S_{2M-1-r}=S_{2M-1}-S_r,\quad\  S_{2M-1}=\frac{4M^2-1}3.\]
\end{lemma}
\begin{proof}
Since $\cot((2M-q)h)=\cot(\pi-qh)=-\cot(qh)$ and $\cot(Mh)=0$, the full sum $P_{2M-1}$ is $0$ and $Q_{2M-1}=2Q_{M-1}$. The sum over $2M-r\le q\le2M-1$ equals $-P_r$ for the cotangent, $Q_r$ for its square, and $S_r$ for $\csc^2$. Subtracting these from the full sums gives the first three identities. The last is the classical formula $\sum_{q=1}^{L-1}\csc^2(q\pi/L)=(L^2-1)/3$ with $L=2M$.
\end{proof}

\section{First kind: the curvature at the nodes}\label{firstkind}
In Sections \ref{firstkind}--\ref{shape}, $n\ge3$, $h=\pi/(2n)$, $\theta_k=(2k-1)h$, $x_k=\cos\theta_k$, and $P_r,Q_r$ are the sums above with $M=n$. Here
\[\ell_m(x)=\frac{T_n(x)}{T_n'(x_m)(x-x_m)},\qquad T_n'(x_m)=\frac{(-1)^{m-1}n}{\sin\theta_m}.\]
Put
\[D(k)=\sin^3\theta_k\;p_k''(x_k),\qquad1\le k\le n-1 .\]
This is the scaled curvature at the \emph{right} end of $I_k$. The nodes are symmetric, so $p_k(x)=p_{n-k}(-x)$ and $x_{k+1}=-x_{n-k}$. Hence the curvature at the \emph{left} end of $I_k$ is
\begin{equation}\label{leftend}
p_k''(x_{k+1})=p_{n-k}''(x_{n-k})=\frac{D(n-k)}{\sin^3\theta_{k+1}} .
\end{equation}

\subsection{The formula of the thesis}
\begin{proposition}\label{thesisformula}
$D(k)=A(k)-B(k)+C(k)$, where
\begin{align*}
A(k)&=\sum_{m<k}F_{km}-\sum_{m>k}F_{km},& F_{km}&=\frac{\cos\theta_k\sin\theta_m}{\cos\theta_k-\cos\theta_m},\\
B(k)&=\sum_{m<k}G_{km}-\sum_{m>k}G_{km},& G_{km}&=\frac{2\sin^2\theta_k\sin\theta_m}{(\cos\theta_k-\cos\theta_m)^2},\\
C(k)&=\frac1{\sin\theta_k}-\frac{n^2+2}3\sin\theta_k .
\end{align*}
\end{proposition}
\begin{proof}
By the signs in Step 1 of Lemma~\ref{geom}, $p_k=\sum_{m\le k}(-1)^{k-m}\ell_m+\sum_{m>k}(-1)^{m-k-1}\ell_m$.

Let $m\ne k$ and $\delta=x_k-x_m$. Since $T_n(x_k)=0$,
\[\ell_m''(x_k)=\frac1{T_n'(x_m)}\Bigl(\frac{T_n''(x_k)}\delta-\frac{2T_n'(x_k)}{\delta^2}\Bigr).\]
The differential equation $(1-x^2)T_n''-xT_n'+n^2T_n=0$ at $x_k$ gives $T_n''(x_k)=\cos\theta_k\,T_n'(x_k)/\sin^2\theta_k$. Also $T_n'(x_k)/T_n'(x_m)=(-1)^{k-m}\sin\theta_m/\sin\theta_k$. Therefore
\[\sin^3\theta_k\,\ell_m''(x_k)=(-1)^{k-m}\Bigl(\frac{\cos\theta_k\sin\theta_m}\delta-\frac{2\sin^2\theta_k\sin\theta_m}{\delta^2}\Bigr)=(-1)^{k-m}(F_{km}-G_{km}).\]
Multiplying by the sign of $\ell_m$ on $I_k$ we obtain $F_{km}-G_{km}$ for $m<k$ and $-(F_{km}-G_{km})$ for $m>k$. These terms add up to $A(k)-B(k)$.

For $m=k$, expanding $T_n$ at $x_k$ gives $\ell_k''(x_k)=T_n'''(x_k)/(3T_n'(x_k))$. Differentiating the differential equation, $(1-x^2)T_n'''-3xT_n''+(n^2-1)T_n'=0$. So
\[\sin^3\theta_k\,\ell_k''(x_k)=\frac{\sin\theta_k}3\Bigl(\frac{3\cos^2\theta_k}{\sin^2\theta_k}-(n^2-1)\Bigr)=\frac{\cos^2\theta_k}{\sin\theta_k}-\frac{n^2-1}3\sin\theta_k=C(k),\]
where $\cos^2\theta_k=1-\sin^2\theta_k$ was used in the last step.
\end{proof}

\subsection{Reduction to cotangent sums}
For $0\le j\le(n-1)/2$ put $\alpha=\alpha_j=(2j+1)h=\theta_{j+1}$, so that $0<\alpha\le\pi/2$, and
\[U_j=P_j+P_{n-j-1}-P_{2j},\qquad V_j=Q_{2j}-Q_j-Q_{n-1}+Q_{n-j-1}.\]
\begin{proposition}\label{exact}
For $0\le j\le(n-1)/2$ with $j\le n-2$,
\begin{equation}\label{right}
D(j+1)=-\cos\alpha\,U_j+\sin\alpha\,V_j+\frac{1+\cos^2\alpha}{\sin\alpha}-\frac{n^2+2}3\sin\alpha,
\end{equation}
and for $1\le j\le(n-1)/2$,
\begin{equation}\label{reflected}
D(n-j)=\cos\alpha\,U_j-\sin\alpha\Bigl(V_j+\frac{n^2-1}3\Bigr).
\end{equation}
\end{proposition}
\begin{proof}
\emph{Step 1.} Let $a=(m-k)h$ and $b=(m+k-1)h$, so that $a=\frac{\theta_m-\theta_k}2$ and $b=\frac{\theta_m+\theta_k}2$. Then
$\cos\theta_k-\cos\theta_m=2\sin a\sin b$, and
\begin{align*}
\cot a+\cot b&=\frac{\sin(a+b)}{\sin a\sin b}=\frac{2\sin\theta_m}{\cos\theta_k-\cos\theta_m},\\
\cot a-\cot b&=\frac{\sin(b-a)}{\sin a\sin b}=\frac{2\sin\theta_k}{\cos\theta_k-\cos\theta_m}.
\end{align*}
Hence
\[F_{km}=\frac{\cos\theta_k}2(\cot a+\cot b),\qquad G_{km}=\frac{\sin\theta_k}2(\cot^2a-\cot^2b).\]

\emph{Step 2: $A$.} Take $k=j+1$, so $\theta_k=\alpha$. As $m$ runs over $1,\dots,j$, $a$ runs over $-jh,\dots,-h$ and $b$ over $(j+1)h,\dots,2jh$. As $m$ runs over $j+2,\dots,n$, $a$ runs over $h,\dots,(n-j-1)h$ and $b$ over $(2j+2)h,\dots,(n+j)h$. So
\begin{align*}
\sum_{m<k}(\cot a+\cot b)&=-P_j+(P_{2j}-P_j),\\
\sum_{m>k}(\cot a+\cot b)&=P_{n-j-1}+(P_{n+j}-P_{2j+1})=2P_{n-j-1}-P_{2j}-\cot\alpha ,
\end{align*}
because $P_{n+j}=P_{n-j-1}$ by Lemma~\ref{refl} and $P_{2j+1}=P_{2j}+\cot\alpha$. The difference is $-2U_j+\cot\alpha$, so
\[A(j+1)=-\cos\alpha\,U_j+\frac{\cos^2\alpha}{2\sin\alpha}.\]

\emph{Step 3: $B$.} In the same way, with $Q_{n+j}=2Q_{n-1}-Q_{n-j-1}$,
\begin{align*}
\sum_{m<k}(\cot^2a-\cot^2b)&=Q_j-(Q_{2j}-Q_j)=2Q_j-Q_{2j},\\
\sum_{m>k}(\cot^2a-\cot^2b)&=Q_{n-j-1}-(Q_{n+j}-Q_{2j+1})=2Q_{n-j-1}-2Q_{n-1}+Q_{2j}+\cot^2\alpha .
\end{align*}
The difference is $-2V_j-\cot^2\alpha$, so
\[B(j+1)=-\sin\alpha\,V_j-\frac{\cos^2\alpha}{2\sin\alpha}.\]
Inserting $A$, $B$ and $C(j+1)=\frac1{\sin\alpha}-\frac{n^2+2}3\sin\alpha$ in Proposition~\ref{thesisformula} gives \eqref{right}.

\emph{Step 4: reflection.} Let now $1\le j\le(n-1)/2$. Then $1\le n-j\le n-1$, so $D(n-j)$ is defined. (For $j=0$ there is nothing to prove in \eqref{reflected}, and $D(n)$ is not defined.) The sums $A(k),B(k)$ and the term $C(k)$ make sense for all $1\le k\le n$. Replace $k$ by $n+1-k$ and $m$ by $n+1-m$. Then $\theta$ becomes $\pi-\theta$, so $F_{km}$ and $G_{km}$ do not change, while $m<k$ and $m>k$ are interchanged. So $A(n+1-k)=-A(k)$, $B(n+1-k)=-B(k)$ and $C(n+1-k)=C(k)$. With $k=j+1$, so that $n+1-k=n-j$, Proposition~\ref{thesisformula} gives
\[D(n-j)=-A(j+1)+B(j+1)+C(j+1)=\cos\alpha\,U_j-\sin\alpha\,V_j+\frac{1-\cos^2\alpha}{\sin\alpha}-\frac{n^2+2}3\sin\alpha ,\]
and $\frac{1-\cos^2\alpha}{\sin\alpha}=\sin\alpha$ gives \eqref{reflected}.
\end{proof}

\section{First kind: where concavity can fail}\label{where}
\begin{theorem}\label{negative}
Let $n\ge3$ and $1\le k\le(n+1)/2$, $k\le n-1$. Then $D(k)<0$.
\end{theorem}
\begin{proof}
Put $j=k-1$, so $0\le j\le(n-1)/2$, and use \eqref{right}. Note that $\cos\alpha\ge0$, and that all cotangents below have arguments in $(0,\pi/2]$, since $2j\le n-1$.

\emph{$U_j\ge0$.} We have $U_j=\sum_{i=1}^{n-j-1}\cot(ih)-\sum_{i=1}^j\cot((j+i)h)$. Since $n-j-1\ge j$, the first sum contains the terms $\cot(ih)\ge\cot((j+i)h)$, $1\le i\le j$, and its other terms are nonnegative.

\emph{Case $j\ge1$.} Also $V_j=\sum_{m=j+1}^{2j}\cot^2(mh)-\sum_{m=n-j}^{n-1}\cot^2(mh)\le\sum_{m=j+1}^{2j}\cot^2(mh)$. By Lemma~\ref{elem} and $h^{-2}=4n^2/\pi^2$,
\[V_j\le\frac{4n^2}{\pi^2}\sum_{m=j+1}^{2j}\frac1{m^2}\le\frac{4n^2}{\pi^2}\int_j^{2j}\frac{dt}{t^2}=\frac{2n^2}{\pi^2j}.\]
Since sine is concave on $[0,\pi/2]$, $\sin\alpha\ge\frac2\pi\alpha=\frac{2j+1}n$. Dividing \eqref{right} by $\sin\alpha$, dropping $-\cot\alpha\,U_j\le0$ and using $1+\cos^2\alpha\le2$,
\[\frac{D(j+1)}{\sin\alpha}\le V_j+\frac{2n^2}{(2j+1)^2}-\frac{n^2+2}3 .\]
If $j\ge2$, the right-hand side is at most $n^2\bigl(\frac2{\pi^2j}+\frac2{(2j+1)^2}-\frac13\bigr)-\frac23$. The bracket decreases in $j$ and at $j=2$ equals $\frac1{\pi^2}+\frac2{25}-\frac13<0$. If $j=1$, we use instead $V_1\le\cot^2(2h)\le\frac1{4h^2}=\frac{n^2}{\pi^2}$, and the bracket becomes $\frac1{\pi^2}+\frac29-\frac13<0$.

\emph{Case $j=0$.} Now $\alpha=h$, $U_0=P_{n-1}\ge\cot h+\cot2h$ (here $n\ge3$) and $V_0=0$. Since $\cos h\cot h=\cos^2h/\sin h$ and $\cos h\cot2h=\frac{\cos2h}{2\sin h}=\frac1{2\sin h}-\sin h$,
\[D(1)\le\frac1{\sin h}-\cos h\cot2h-\frac{n^2+2}3\sin h=\frac1{2\sin h}-\frac{n^2-1}3\sin h .\]
On $[0,\pi/6]$ concavity gives $\sin h\ge\frac{3h}\pi=\frac3{2n}$. So $(n^2-1)\sin^2h\ge\frac94\bigl(1-\frac1{n^2}\bigr)\ge2>\frac32$, that is, $D(1)<0$.
\end{proof}

\begin{corollary}\label{pairs}
Concavity fails on $I_j$ and on $I_{n-j}$ if and only if $D(n-j)>0$, for $1\le j\le(n-1)/2$. If $n$ is even, it holds on the central interval $I_{n/2}$. Hence
\[N(n)=2\,\#\{1\le j\le(n-1)/2:\ D(n-j)>0\}.\]
When $D(n-j)>0$ there is exactly one inflection point $\xi_{n,j}$ in $I_j$, and the convex part of $I_j$ is $[x_{j+1},\xi_{n,j}]$.
\end{corollary}
\begin{proof}
By \eqref{leftend} the curvatures at the right and left ends of $I_j$ have the signs of $D(j)$ and $D(n-j)$. If $j\le n/2$ then $D(j)<0$ by Theorem~\ref{negative}; for $j=n/2$ both signs are that of $D(n/2)<0$. The rest is Lemma~\ref{geom} and symmetry.
\end{proof}

\begin{lemma}[Localization]\label{loc}
If $1\le j\le(n-1)/2$ and $D(n-j)>0$, then
\[2j+1<\frac{6n^2}{\pi(n^2-1)}\,(1+\log n).\]
Consequently, for all sufficiently large $n$, $D(n-j)>0$ implies $j\le\log n$.
\end{lemma}
\begin{proof}
First, $V_j=\sum_{r=1}^j\bigl[\cot^2((j+r)h)-\cot^2((n-j+r-1)h)\bigr]\ge0$, because $j+r\le n-j+r-1$ and $\cot^2$ decreases on $(0,\pi/2]$. Second, $U_j=P_{n-j-1}-(P_{2j}-P_j)\le P_{n-1}$, and by Lemma~\ref{elem} $P_{n-1}\le h^{-1}H_{n-1}\le\frac{2n}\pi(1+\log n)$, where $H_r=\sum_{q\le r}q^{-1}$. So $D(n-j)>0$ and \eqref{reflected} imply
\[\frac{n^2-1}3\sin\alpha<\cos\alpha\,U_j\le\frac{2n}\pi(1+\log n).\]
Now use $\sin\alpha\ge(2j+1)/n$. The last statement holds because $3/\pi<1$.
\end{proof}
With Corollary~\ref{pairs} this gives $N(n)<\frac{6n^2}{\pi(n^2-1)}(1+\log n)$ for all $n\ge3$, which for large $n$ improves the bound of the thesis by a factor of about $2$. The true constant is smaller, as we show next.

\section{First kind: how many intervals}\label{count}
Let $H_r^{(2)}=\sum_{q\le r}q^{-2}$, let $\gamma$ be Euler's constant, and put
\begin{equation}\label{K}
K_j=(H_{2j}-H_j)+(2j+1)\bigl(H^{(2)}_{2j}-H^{(2)}_j\bigr)+\frac{\pi^2}{12}(2j+1)-\gamma+\log\frac\pi2 .
\end{equation}
\subsection{The uniform expansion}
\begin{lemma}\label{Pn}
$hP_{n-1}=\log n+\gamma+\log\frac2\pi+O(n^{-2})$.
\end{lemma}
\begin{proof}
The function $f(t)=\cot t-\frac1t$, $f(0)=0$, is smooth on $[0,\pi/2]$, with $f(\pi/2)=-\frac2\pi$ and
\[\int_0^{\pi/2}f(t)\,dt=\Bigl[\log\frac{\sin t}t\Bigr]_0^{\pi/2}=\log\frac2\pi .\]
The trapezoidal rule with step $h=\frac{\pi/2}n$ has error $O(h^2)$, so
\[h\sum_{m=1}^{n-1}f(mh)=\log\frac2\pi-\frac h2f\Bigl(\frac\pi2\Bigr)+O(h^2)=\log\frac2\pi+\frac1{2n}+O(n^{-2}).\]
Finally $hP_{n-1}=H_{n-1}+h\sum_{m=1}^{n-1}f(mh)$ and $H_{n-1}=\log n+\gamma-\frac1{2n}+O(n^{-2})$; the terms $\pm\frac1{2n}$ cancel.
\end{proof}

\begin{theorem}\label{uniform}
There is an absolute constant $C$ such that for $j\ge1$ and $(2j+1)h\le1$,
\[\bigl|hD(n-j)-(\log n-K_j)\bigr|\le C\,\frac{j^3+j^2\log n}{n^2}.\]
\end{theorem}
\begin{proof}
Constants in $O$ are absolute. All arguments $mh$ with $m\le2j$, and $\alpha$, are at most $1$.

\emph{The sum $U_j$.} Since $\cot((n-r)h)=\tan(rh)$,
\[hU_j=hP_{n-1}-h\sum_{r=1}^j\tan(rh)-h\sum_{m=j+1}^{2j}\cot(mh).\]
As $\tan t\le2t$ on $[0,1]$, the first sum contributes $O(j^2h^2)$. By Lemma~\ref{elem}, $h\cot(mh)=\frac1m+O(mh^2)$, so the second equals $H_{2j}-H_j+O(j^2h^2)$. With Lemma~\ref{Pn},
\begin{equation}\label{U}
hU_j=\log n+\gamma+\log\tfrac2\pi-(H_{2j}-H_j)+O(j^2h^2).
\end{equation}

\emph{The sum $V_j$.} Similarly $h^2V_j=h^2\sum_{m=j+1}^{2j}\cot^2(mh)-h^2\sum_{r=1}^j\tan^2(rh)$. By Lemma~\ref{elem} $h^2\cot^2(mh)=\frac1{m^2}+O(h^2)$, and $h^2\tan^2(rh)=O(r^2h^4)$. Since $jh\le1$,
\begin{equation}\label{V}
h^2V_j=H^{(2)}_{2j}-H^{(2)}_j+O(jh^2).
\end{equation}

\emph{The factors.} From $0\le\alpha-\sin\alpha\le\alpha^3/6$ we get $\frac{\sin\alpha}h=2j+1+O(j^3h^2)$; also $\cos\alpha=1+O(j^2h^2)$ and $h^2\frac{n^2-1}3=\frac{\pi^2}{12}-\frac{h^2}3$.

\emph{Assembly.} By \eqref{reflected},
\[hD(n-j)=\cos\alpha\cdot hU_j-\frac{\sin\alpha}h\Bigl(h^2V_j+\frac{\pi^2}{12}-\frac{h^2}3\Bigr).\]
Since $hU_j=O(1+\log n)$, the first product is \eqref{U} with an additional error $O(j^2h^2(1+\log n))$. Since $H_{2j}^{(2)}-H_j^{(2)}<\frac1{2j}$, the bracket is bounded, and the second product is
\[(2j+1)\Bigl(H^{(2)}_{2j}-H^{(2)}_j+\frac{\pi^2}{12}\Bigr)+O(j^3h^2).\]
Subtracting, and comparing with \eqref{K}, we obtain the theorem.
\end{proof}

\begin{lemma}\label{Kprop}
Put $a=\pi^2/6$ and $K_*=\log\pi+1+\frac{\pi^2}{12}-\gamma$. Then
\[K_{j+1}-K_j>a-\tfrac32>0\quad(j\ge1),\qquad K_j=aj+K_*-\frac1{2j}-\frac1{48j^2}+O(j^{-3}).\]
\end{lemma}
\begin{proof}
The difference $H_{2j}-H_j$ increases, since $\frac1{2j+1}+\frac1{2j+2}-\frac1{j+1}>0$. Let $W_j=(2j+1)(H^{(2)}_{2j}-H^{(2)}_j)$. Then $0<W_j<(2j+1)\int_j^{2j}t^{-2}dt=1+\frac1{2j}\le\frac32$, so $W_{j+1}-W_j>-\frac32$. The term $\frac{\pi^2}{12}(2j+1)$ increases by $a$. This proves the first claim.

From $H_m=\log m+\gamma+\frac1{2m}-\frac1{12m^2}+O(m^{-4})$ and $H^{(2)}_m=\frac{\pi^2}6-\frac1m+\frac1{2m^2}-\frac1{6m^3}+O(m^{-5})$,
\[H_{2j}-H_j=\log2-\frac1{4j}+\frac1{16j^2}+O(j^{-4}),\qquad H^{(2)}_{2j}-H^{(2)}_j=\frac1{2j}-\frac3{8j^2}+\frac7{48j^3}+O(j^{-5}).\]
Multiplying the latter by $2j+1$ gives $W_j=1-\frac1{4j}-\frac1{12j^2}+O(j^{-3})$. Adding up proves the second claim.
\end{proof}

\begin{theorem}\label{counting}
$N(n)=\frac{12}{\pi^2}\log n+O(1)$. For large $n$ there is $J=J(n)$ such that $D(n-j)>0$ for $1\le j\le J$ and $D(n-j)\le0$ for $J<j\le(n-1)/2$.
\end{theorem}
\begin{proof}
By Lemma~\ref{loc} we may restrict to $j\le\log n$. There Theorem~\ref{uniform} gives $hD(n-j)=\log n-K_j+\varepsilon_{n,j}$ with $\max_j|\varepsilon_{n,j}|=O(\log^3n/n^2)\to0$. Once $|\varepsilon_{n,j}|<\frac12(a-\frac32)$, Lemma~\ref{Kprop} shows that $hD(n-j)$ is strictly decreasing in $j\le\log n$. This gives $J$. Since $K_j=aj+O(1)$, the condition $hD(n-j)>0$ gives $J=\frac1a\log n+O(1)=\frac6{\pi^2}\log n+O(1)$ (this is less than $\log n$, so the restriction $j\le\log n$ does no harm). By Corollary~\ref{pairs}, $N(n)=2J$.
\end{proof}
This proves (b) and (c) of Theorem~\ref{A}.

\begin{figure}[htbp]\centering\includegraphics[width=.8\linewidth]{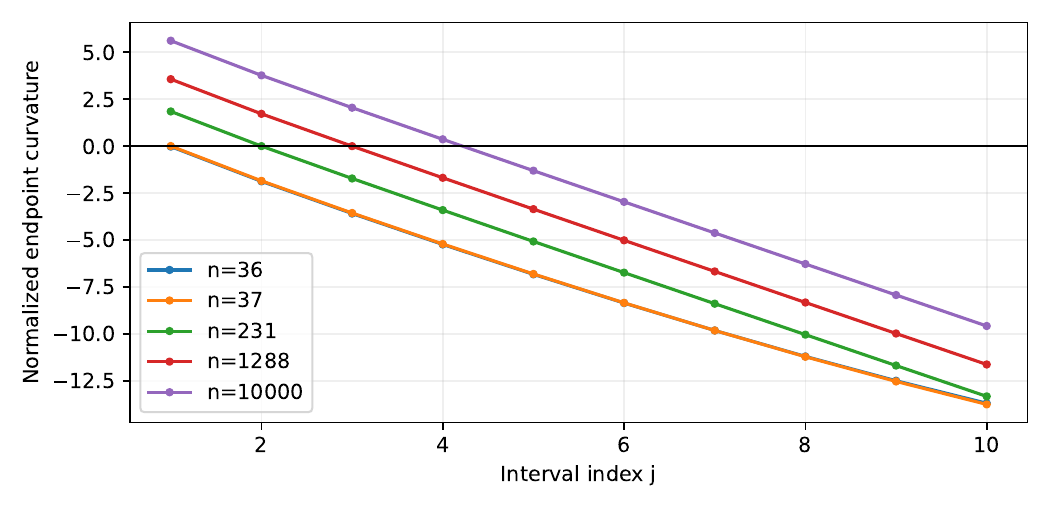}\caption{The values $hD(n-j)$ for several $n$. Concavity fails on $I_j$ exactly when the value is positive.}\end{figure}
\begin{figure}[htbp]\centering\includegraphics[width=.8\linewidth]{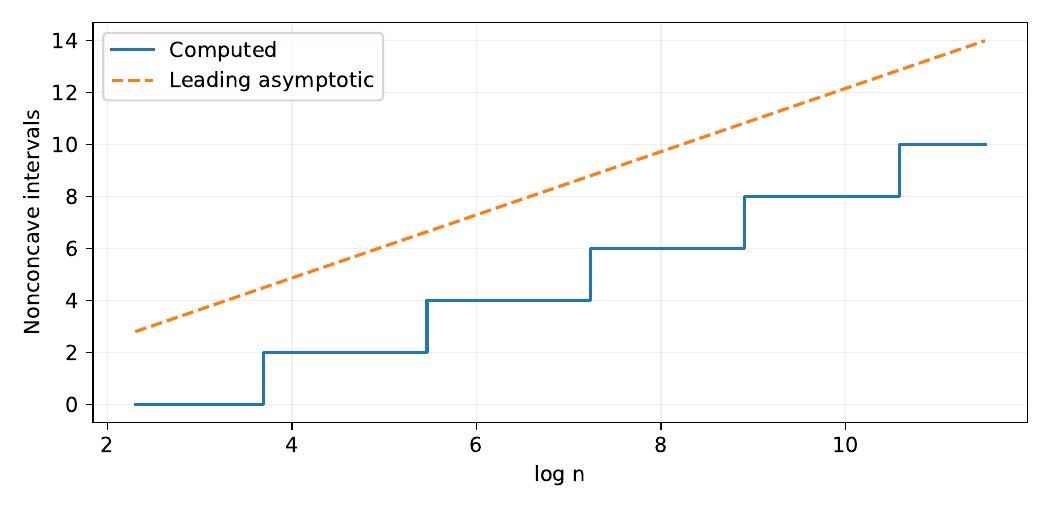}\caption{The number $N(n)$ and its leading asymptotic term $\frac{12}{\pi^2}\log n$. The steps occur at the thresholds $n_j$ of Theorem~\ref{thresholds}.}\end{figure}

\subsection{When each interval joins}
Let $E_j=e^{K_j}$, and let $n_j$ be the smallest $n\ge2j+1$ with $D(n-j)>0$; it exists by Theorem~\ref{uniform}.
\begin{theorem}\label{thresholds}
There is an absolute constant $c$ such that for all large $j$ and all $n\ge2j+1$ with $|n-E_j|>cj^3/E_j$,
\[D(n-j)>0\iff n>E_j .\]
Consequently, for large $j$, $D(n-j)>0$ for every $n\ge n_j$, and
\[E_j-\frac{cj^3}{E_j}\le n_j\le E_j+1+\frac{cj^3}{E_j},\qquad\frac{n_{j+1}}{n_j}\to e^{\pi^2/6},\]
\[n_j=\pi e^{1+\pi^2/12-\gamma}\,e^{\pi^2j/6}\Bigl(1-\frac1{2j}+\frac5{48j^2}+O(j^{-3})\Bigr).\]
\end{theorem}
\begin{proof}
For $n\ge3$ we have $\frac{6n^2}{\pi(n^2-1)}\le\frac{27}{4\pi}<2.15$. So by Lemma~\ref{loc}, $D(n-j)>0$ forces $n>m_j:=\exp\bigl(\frac{2j+1}{2.15}-1\bigr)$. Hence $D(n-j)\le0$ for $n\le m_j$. As $a>\frac2{2.15}$, $m_j<\frac12E_j$ for large $j$, so these $n$ satisfy the claim.

Let $n>m_j$. Then $j=O(\log n)$, so Theorem~\ref{uniform} applies, and its error $\rho=\rho(n,j)$ satisfies $\rho=O(\log^3n/n^2)$, which tends to $0$ as $j\to\infty$, uniformly in $n>m_j$. If $n\le\frac12E_j$, then $\log n-K_j\le-\log2$, and $D(n-j)<0$ for large $j$. If $n\ge2E_j$, then $\log n-K_j\ge\log2$, and $D(n-j)>0$.

Let $\frac12E_j<n<2E_j$. Then $\log n=K_j+O(1)=O(j)$, so $|\rho|\le c_1j^3/E_j^2$. By the mean value theorem $|\log n-K_j|=|\log n-\log E_j|\ge\frac{|n-E_j|}{2E_j}$. If $|n-E_j|>2c_1j^3/E_j$, this exceeds $|\rho|$, and $D(n-j)$ has the sign of $n-E_j$. This proves the equivalence with $c=2c_1$.

For large $j$ the interval $|n-E_j|\le cj^3/E_j$ has length less than $1$ and contains at most one integer. So the sign changes from nonpositive to positive exactly once, which gives persistence and the bounds for $n_j$. The remaining formulas follow from Lemma~\ref{Kprop}: $e^{-\frac1{2j}-\frac1{48j^2}+O(j^{-3})}=1-\frac1{2j}+\bigl(\frac18-\frac1{48}\bigr)\frac1{j^2}+O(j^{-3})$.
\end{proof}
Theorem~\ref{thresholds} says more than that $N(n)$ grows logarithmically. For large $n$, $N(n)$ is a staircase: it is constant except at the thresholds $n_j$, where it increases by $2$, one new interval joining at each end of the node set. The thresholds are exponentially separated, since
\[\lim_{j\to\infty}\frac{n_{j+1}}{n_j}=e^{\pi^2/6}\approx5.1807 .\]
Thus, asymptotically, the number of nodes must be multiplied by about $5.18$ before another pair of intervals appears on which concavity fails. The first thresholds are $37$, $231$ and $1288$ (see Section~\ref{numerics}), with ratios $6.24$ and $5.58$. For the second kind the situation is different: by \eqref{nustar2} the thresholds grow quadratically, and the ratio of consecutive thresholds tends to $1$.

Moreover, for large $j$, $n_j=\lceil E_j\rceil$ unless $E_j$ lies within $cj^3/E_j$ of an integer. For $j=1,2,3$ the identity holds by the computation in Section~\ref{numerics}. We do not know whether an exception exists.

\subsection{The first failure}
\begin{theorem}\label{37}
For $3\le n\le36$ the Lebesgue function is strictly concave between all adjacent nodes. For every $n\ge37$ concavity fails on $I_1$ and $I_{n-1}$.
\end{theorem}
\begin{proof}
\emph{$n\ge40$.} For $j=1$ we have $U_1=P_{n-2}-\cot2h$ and $V_1=\cot^22h-\tan^2h$, so by \eqref{reflected}
\[hD(n-1)\ge h\cos3h\,(P_{n-2}-\cot2h)-h\sin3h\Bigl(\cot^22h+\frac{n^2-1}3\Bigr).\]
The function $f(t)=\cot t-\frac1t$ is negative and decreasing on $(0,\pi/2]$ by Lemma~\ref{elem} (its derivative is $-\psi$). Hence
\[h\sum_{m=1}^{n-2}f(mh)\ge\int_h^{(n-1)h}f(t)\,dt\ge\int_0^{\pi/2}f(t)\,dt=\log\frac2\pi ,\]
and $hP_{n-2}=H_{n-2}+h\sum_{m\le n-2}f(mh)\ge\log(n-2)+\gamma+\log\frac2\pi$. Moreover $h\cot2h\le\frac12$, $h\sin3h\cot^22h\le3h^2\cdot\frac1{4h^2}=\frac34$ and $h\sin3h\cdot\frac{n^2-1}3\le h^2n^2=\frac{\pi^2}4$. Altogether
\[hD(n-1)\ge\cos\frac{3\pi}{2n}\Bigl(\log(n-2)+\gamma+\log\frac2\pi-\frac12\Bigr)-\frac34-\frac{\pi^2}4 .\]
For $n\ge40$ both factors of the product are positive and increasing in $n$, and at $n=40$ the right-hand side exceeds $0.02$.

\emph{$n\le39$.} The numbers $hD(n-j)$, $3\le n\le39$, $1\le j\le(n-1)/2$, were enclosed in interval arithmetic with 128-bit precision, using \eqref{reflected}; the program is \texttt{verify\_lebesgue.py}, one of the ancillary files described at the end of the paper. For $n\le36$ all of them are negative; the largest is $-0.02155\ldots$, at $(n,j)=(36,1)$. For $n=37,38,39$ the value with $j=1$ is positive; at $n=37$ it is $0.00633\ldots$. Now apply Corollary~\ref{pairs}. The concavity for $n\le36$ is strict because $p_k''<0$ on all of $I_k$ by Lemma~\ref{geom}.
\end{proof}
This proves (a) of Theorem~\ref{A}.

\section{First kind: the shape of the convex parts}\label{shape}
We now locate the inflection points. Let
\[b_j=(j+\tfrac12)\pi=n\theta_{j+1},\qquad x=\cos\frac zn,\qquad z=b_j-u,\qquad0\le u\le\frac\pi2 .\]
So $u=0$ is the node $x_{j+1}$, and $u$ increases into $I_j$. Put $\Lambda(u)=\Lambda_{n,j}(u)=\lambda_n\bigl(\cos\frac{b_j-u}n\bigr)$.

\subsection{The Lebesgue function near a node}
The key to this section is the following uniform $C^3$ approximation: near a node, in the variable $u$, the Lebesgue function is $\frac2\pi\log n\,\sin u$ up to an error that is bounded in $C^3[0,\frac\pi2]$, uniformly in $n$ and $j$. Two derivatives are needed for the curvature, and the third for the mean value theorem in the proof of Theorem~\ref{profile}.

\begin{lemma}[Uniform $C^3$ approximation]\label{key}
There is an absolute constant $C$ such that for $n\ge8$, $1\le j\le n/8$ and $0\le u\le\pi/2$,
\[\Lambda(u)=\frac2\pi\log n\,\sin u+E(u),\qquad|E^{(r)}(u)|\le C\quad(r=0,1,2,3).\]
\end{lemma}
\begin{proof}
\emph{Step 1: representation.} Let $v_m=n\theta_m=(m-\frac12)\pi$, so $v_{j+1}=b_j$. From $|\ell_m(x)|=\frac{|\cos z|\sin\theta_m}{n|x-x_m|}$ and Step 1 of the proof of Proposition~\ref{exact}, with $\theta_k$ replaced by $z/n$,
\[\frac{\sin\theta_m}{x-x_m}=\frac12\Bigl(\cot\frac{v_m-z}{2n}+\cot\frac{v_m+z}{2n}\Bigr).\]
On $I_j$ we have $x>x_m$ if and only if $m\ge j+1$, and $|\cos z|=\sin u$. Hence
\[\Lambda(u)=\sin u\sum_{m=1}^n\frac{\epsilon_m}{2n}\Bigl(\cot\frac{v_m-b_j+u}{2n}+\cot\frac{v_m+b_j-u}{2n}\Bigr),\qquad\epsilon_m=\begin{cases}-1,&m\le j,\\+1,&m\ge j+1.\end{cases}\]
We write this as $\Lambda(u)=g(u)+\sin u\,R(u)$, where $g$ is the term with $m=j+1$ and $R$ is the sum of the others.

\emph{Step 2: the term $g$.} Here
\[g(u)=\frac{\sin u}u\cdot\zeta\Bigl(\frac u{2n}\Bigr)+\frac{\sin u}{2n}\cot\frac{2b_j-u}{2n},\qquad\zeta(w)=w\cot w .\]
The first product has bounded derivatives, since $\frac{\sin u}u$ and $\zeta$ are smooth on the relevant bounded intervals. In the second, $2b_j-u\ge2\pi$ and $\frac{2b_j-u}{2n}\le\frac{(2j+1)\pi}{2n}\le\frac\pi4$. The function $t^{r+1}\cot^{(r)}(t)$ is smooth, hence bounded, on $|t|\le\frac{9\pi}{16}$, so
\begin{equation}\label{cotder}
|\cot^{(r)}(t)|\le C_r|t|^{-r-1},\qquad0<|t|\le\tfrac{9\pi}{16}.
\end{equation}
So the $r$th derivative of $\frac1{2n}\cot\frac{2b_j-u}{2n}$ is at most $C_r(2b_j-u)^{-r-1}\le C_r$. Hence $g^{(r)}=O(1)$ for $r\le3$.

\emph{Step 3: derivatives of $R$.} For $m\ne j+1$ and $0\le u\le\frac\pi2$, $|v_m-b_j+u|=|(m-j-1)\pi+u|\ge\frac\pi2|m-j-1|$, and $v_m+b_j-u=(m+j)\pi-u\ge\frac\pi2(m+j)$. The arguments of the cotangents do not exceed $\frac{(n+j)\pi}{2n}\le\frac{9\pi}{16}$ in absolute value. By \eqref{cotder}, for $r=1,2,3$,
\[|R^{(r)}(u)|\le C_r\sum_{m\ne j+1}\Bigl(\frac1{(\frac\pi2|m-j-1|)^{r+1}}+\frac1{(\frac\pi2(m+j))^{r+1}}\Bigr)=O(1),\]
because the powers of $2n$ cancel and $r+1\ge2$.

\emph{Step 4: the value of $R$.} At $u=0$ the arguments are $\frac{v_m-b_j}{2n}=(m-j-1)h$ and $\frac{v_m+b_j}{2n}=(m+j)h$. These are the arguments $a,b$ in Step 2 of the proof of Proposition~\ref{exact}, with $k=j+1$. The sums computed there give
\[R(0)=\frac1{2n}\bigl(2U_j-\cot\alpha\bigr)=\frac2\pi\,hU_j-\frac h\pi\cot\alpha ,\]
since $\frac1{2n}=\frac h\pi$. Now $0\le h\cot\alpha\le\frac1{2j+1}$. Moreover $hU_j=\log n+O(1)$. Indeed, $U_j=P_{n-1}-\sum_{r\le j}\tan(rh)-\sum_{m=j+1}^{2j}\cot(mh)$; here $hP_{n-1}=\log n+O(1)$ by Lemma~\ref{Pn}, $h\sum_{r\le j}\tan(rh)\le jh=O(1)$ as $jh\le\frac\pi{16}$, and $h\sum_{m=j+1}^{2j}\cot(mh)\le H_{2j}-H_j\le1$. So $R(0)=\frac2\pi\log n+O(1)$, and by Step 3 with $r=1$ the same holds for $R(u)$, $0\le u\le\frac\pi2$.

\emph{Step 5.} Now $E=g+\sin u\,\bigl(R-\frac2\pi\log n\bigr)$, and the claim follows from Steps 2--4 and the product rule.
\end{proof}

\subsection{The sign of the curvature}
Measure length by $s=n^2(x-x_{j+1})$, and let $'$ denote $d/du$. From $x=\cos\frac{b_j-u}n$ we get $\frac{ds}{du}=\sigma(u):=n\sin\frac zn$ and $\sigma'=-\cos\frac zn$. Therefore
\begin{equation}\label{Phi}
\frac{d^2\lambda_n}{ds^2}=\frac1\sigma\Bigl(\frac{\Lambda'}\sigma\Bigr)'=\frac{\Phi(u)}{\sigma(u)^2},\qquad\Phi=\Lambda''+q\Lambda',\qquad q(u)=\frac1n\cot\frac zn .
\end{equation}
So $\Phi$ has the sign of the curvature of $\lambda_n$ in $x$. For $j\le n/8$ we have $\frac zn\le\frac{3\pi}{16}$, and Lemma~\ref{elem} gives
\begin{equation}\label{q}
q=\frac1z+O\Bigl(\frac z{n^2}\Bigr),\qquad q'=\frac1{n^2}\csc^2\frac zn=\frac1{z^2}+O\Bigl(\frac1{n^2}\Bigr),\qquad j\pi\le z\le b_j .
\end{equation}

\begin{theorem}[Fixed index]\label{fixed}
Let $j\ge1$ be fixed, and let $z_j$ be the solution of $\tan z=z$ in $(j\pi,b_j)$. As $n\to\infty$,
\[n^2(1-\xi_{n,j})\to\frac{z_j^2}2,\qquad n^2(\xi_{n,j}-x_{j+1})\to\frac{b_j^2-z_j^2}2 .\]
Moreover,
\begin{equation}\label{limitlength}
\frac{b_j^2-z_j^2}2=1+\frac1{6\pi^2(j+\frac12)^2}+O(j^{-4}),
\end{equation}
and for $j=1$ this limit is $1.00794\ldots$.
\end{theorem}
\begin{proof}
By Lemma~\ref{key} and \eqref{q}, uniformly on $[0,\frac\pi2]$,
\[\frac{\Phi(u)}{\frac2\pi\log n}\to\varphi(u):=\frac{\cos u}{b_j-u}-\sin u .\]
Here $\varphi(0)=\frac1{b_j}>0$ and $\varphi(\frac\pi2)=-1$. With $z=b_j-u\ge j\pi>1$,
\[\varphi'(u)=-\cos u\Bigl(1-\frac1{z^2}\Bigr)-\frac{\sin u}z<0 .\]
So $\varphi$ has a unique zero $u_j\in(0,\frac\pi2)$. For large $n$, $D(n-j)>0$, and $\Phi$ has a single zero on $[0,\frac\pi2]$: it is positive at $0$ and negative at $\frac\pi2$, and by Corollary~\ref{pairs} $I_j$ contains only one inflection point. By uniform convergence this zero tends to $u_j$. At $z=b_j-u_j$ we have $\cos u_j=|\sin z|$ and $\sin u_j=|\cos z|$, and $\varphi(u_j)=0$ says $\tan z=z$ (on $(j\pi,b_j)$ the tangent is positive). So $z=z_j$. The limits follow from $n^2(1-\cos\frac zn)\to\frac{z^2}2$. 

It remains to prove \eqref{limitlength}. We have $\tan u_j=\frac1{b_j-u_j}$, so $u_j=O(b_j^{-1})$. Expanding both sides,
\[u_j+\frac{u_j^3}3+O(b_j^{-5})=\frac1{b_j}+\frac{u_j}{b_j^2}+O(b_j^{-5}).\]
Inserting $u_j=\frac1{b_j}+O(b_j^{-3})$ in the terms of third order gives $u_j=\frac1{b_j}+\frac2{3b_j^3}+O(b_j^{-5})$. Hence
\[\frac{b_j^2-z_j^2}2=b_ju_j-\frac{u_j^2}2=1+\frac2{3b_j^2}-\frac1{2b_j^2}+O(b_j^{-4})=1+\frac1{6b_j^2}+O(b_j^{-4}).\qedhere\]
\end{proof}
\begin{remark}\label{sinc}
The numbers $z_1=4.49340\ldots,z_2,\dots$ are the positive solutions of $\tan z=z$, that is, the positive stationary points of $\frac{\sin z}z$, since
\[\frac d{dz}\,\frac{\sin z}z=\frac{z\cos z-\sin z}{z^2}.\]
The reason is the following. Put $y=n^2(1-x)$, so that $y\to\frac{z^2}2$. By Lemma~\ref{key}, $\frac{\lambda_n}{\log n}$ is close to $\frac2\pi|\cos z|$. As $\frac d{dy}=\frac1z\frac d{dz}$ in the limit, the first derivative of $\cos z$ with respect to $y$ is $-\frac{\sin z}z$. So the second derivative vanishes exactly where $\frac{\sin z}z$ is stationary.
\end{remark}

\begin{theorem}[All indices]\label{profile}
For $1\le j\le\lfloor\frac{n-1}2\rfloor$ let $s_{n,j}$ be the scaled length of the convex part of $I_j$: $s_{n,j}=n^2(\xi_{n,j}-x_{j+1})$ if $D(n-j)>0$, and $s_{n,j}=0$ if concavity holds on $I_j$. There are $n_0$ and $C$ such that for $n\ge n_0$ and all $1\le j\le\lfloor\frac{n-1}2\rfloor$ with $D(n-j)>0$,
\[s_{n,j}=\frac{hD(n-j)}{\log n}\,(1+\eta_{n,j}),\qquad|\eta_{n,j}|\le C\Bigl(\frac1{j^2}+\frac1{\log n}\Bigr),\]
where $hD(n-j)=\log n-K_j+O(\log^3n/n^2)$.
\end{theorem}
\begin{proof}
By Lemma~\ref{loc}, $j\le\log n$ for large $n$. Write $\Delta=hD(n-j)>0$ and $L=\log n$.

\emph{Step 1: $\Phi(0)$.} By \eqref{leftend}, $\frac{d^2\lambda_n}{ds^2}$ at $u=0$ is $n^{-4}D(n-j)/\sin^3\alpha$, and $\sigma(0)=n\sin\alpha$. So by \eqref{Phi} and $h^{-1}=\frac{2n}\pi$,
\[\Phi(0)=\frac{D(n-j)}{n^2\sin\alpha}=\frac2\pi\cdot\frac\Delta{n\sin\alpha}=\frac{2\Delta}{\pi b_j}\Bigl(1+O\Bigl(\frac{j^2}{n^2}\Bigr)\Bigr),\]
since $n\alpha=b_j$.

\emph{Step 2: $\Phi'$.} By Lemma~\ref{key} and \eqref{q},
\[\Phi'=\Lambda'''+q\Lambda''+q'\Lambda'=-\frac{2L}\pi\bigl(\cos u+q\sin u-q'\cos u\bigr)+O(1).\]
There are $j_0$ and $n_0$ such that for $j\ge j_0$, $n\ge n_0$ and $0\le u\le\frac\pi4$ we have $\Phi'(u)\le-\frac L4$, because $\cos u\ge\frac1{\sqrt2}$, $q\sin u\ge0$ and $q'=O(j^{-2})$.

\emph{Step 3: the zero, for $j\ge j_0$.} Since $\Delta=O(L)$, Step 1 gives $0<\Phi(0)=O(L/j)$. With Step 2, $\Phi$ has a zero $u_0$ with $0<u_0=O(1/j)$, after enlarging $j_0$ so that this is less than $\frac\pi4$. By Lemma~\ref{geom} it corresponds to $\xi_{n,j}$. On $[0,u_0]$ we have $\cos u=1+O(j^{-2})$ and $q\sin u=O(j^{-2})$, so $\Phi'=-\frac{2L}\pi\bigl(1+O(j^{-2}+L^{-1})\bigr)$. By the mean value theorem $\Phi(0)=-u_0\Phi'(u^*)$ for some $u^*\in(0,u_0)$. Thus
\[u_0=\frac\Delta{b_jL}\Bigl(1+O\Bigl(\frac1{j^2}+\frac1L\Bigr)\Bigr).\]

\emph{Step 4: the length.} We have $s_{n,j}=\int_0^{u_0}n\sin\frac{b_j-u}n\,du=b_ju_0\bigl(1+O(j^{-2})\bigr)$, since $n\sin\frac zn=z+O(z^3/n^2)$ and $u_0/b_j=O(j^{-2})$. This proves the theorem for $j\ge j_0$.

\emph{Step 5: $j<j_0$.} For these finitely many $j$, $\Delta/L\to1$ and $s_{n,j}$ converges to a positive limit by Theorem~\ref{fixed}. So $\eta_{n,j}$ is bounded, which is all that is claimed when $j$ is bounded.
\end{proof}

\begin{remark}\label{mult}
The error in Theorem~\ref{profile} is multiplicative. So the theorem remains meaningful when $hD(n-j)$ is very small, that is, when concavity has only just begun to fail on $I_j$; an additive error of order $\frac1{\log n}$ would give no information there. This is achieved by applying the mean value theorem to $\Phi$ between the node and the inflection point, instead of approximating $\Phi$ and then locating the zero of the approximation. Near a threshold the exact value $hD(n-j)$ from \eqref{reflected} must be used, since $\log n-K_j$ approximates it only up to $O(\log^3n/n^2)$.

The term $\frac1{j^2}$ in the bound for $\eta_{n,j}$ cannot be replaced by one of smaller order. For fixed $j$ we have $hD(n-j)/\log n\to1$, so as $n\to\infty$, $\eta_{n,j}$ tends to $\frac{b_j^2-z_j^2}2-1$, which by \eqref{limitlength} equals $\frac1{6\pi^2(j+\frac12)^2}+O(j^{-4})$.
\end{remark}

\begin{corollary}\label{length}
\begin{enumerate}
\item[(i)] Let $1\le j=j(n)\le\lfloor\frac{n-1}2\rfloor$. If $j\to\infty$ and $j/\log n\to c\ge0$, then $s_{n,j}\to\bigl(1-\frac{\pi^2}6c\bigr)_+$. If $j/\log n\ge\frac6{\pi^2}+\delta$ for a fixed $\delta>0$, then $s_{n,j}=0$ for all large $n$.
\item[(ii)] $B(n)=\dfrac6{\pi^2}\dfrac{\log n}{n^2}+O(n^{-2})$, and $\dfrac{B(n)}{N(n)}\sim\dfrac1{2n^2}$.
\item[(iii)] If one of the $N(n)$ intervals is chosen at random with equal probabilities, the scaled length of its convex part converges in distribution to the uniform distribution on $[0,1]$. All positive moments converge as well: with $J=\frac12N(n)$, for every fixed $p>0$,
\[\lim_{n\to\infty}\frac1J\sum_{j=1}^Js_{n,j}^{\,p}=\frac1{p+1}.\]
In particular the mean tends to $\frac12$ and the variance to $\frac1{12}$.
\end{enumerate}
\end{corollary}
\begin{proof}
(i) follows from Theorem~\ref{profile} and $K_j=aj+O(1)$ where $D(n-j)>0$. The last statement follows from $J=\frac6{\pi^2}\log n+O(1)$ in Theorem~\ref{counting}.

(ii) Let $J$ be as in Theorem~\ref{counting} and $L=\log n$. By symmetry $n^2B(n)=2\sum_{j\le J}s_{n,j}$. Here $hD(n-j)/L=1-\frac{aj}L+O(\frac1L)$ is bounded, $J=\frac La+O(1)$, and $\sum_{j\le J}(\frac1{j^2}+\frac1L)=O(1)$. So
\[n^2B(n)=2\sum_{j\le J}\Bigl(1-\frac{aj}L\Bigr)+O(1)=2J-\frac{aJ^2}L+O(1)=\frac La+O(1).\]
Divide by $N(n)=2J$ for the second statement.

(iii) By Theorem~\ref{profile} and $J=\frac La+O(1)$, $s_{n,j}=1-\frac jJ+O(\frac1{j^2}+\frac1L)$ for $j\le J$, and the $s_{n,j}$ are bounded. For continuous $f$, the terms with $j\le\sqrt J$ contribute $O(J^{-1/2})$ to $\frac1J\sum_{j\le J}f(s_{n,j})$, and for the others $f(s_{n,j})=f(1-\frac jJ)+o(1)$ uniformly. So the average tends to $\int_0^1f(t)\,dt$. The function $f(t)=t^p$ is continuous on $[0,\infty)$, and $\int_0^1t^p\,dt=\frac1{p+1}$. The variance is $\frac13-\frac14=\frac1{12}$.
\end{proof}
Part (ii) is Theorem~\ref{A}(d). It has a simple geometric meaning: the number of intervals on which concavity fails grows without bound, but the total length of the convex parts tends to $0$, and the average convex part has length asymptotic to $\frac1{2n^2}$. Table~\ref{t0} collects the limits of $s_{n,j}$.
\begin{table}[htbp]\centering\begin{tabular}{ll}\toprule
Range of $j$, $\ 1\le j\le\lfloor\frac{n-1}2\rfloor$&Limit of $s_{n,j}$\\\midrule
$j$ fixed&$\frac12(b_j^2-z_j^2)$\\
$j\to\infty$, $\ j=o(\log n)$&$1$\\
$j/\log n\to c>0$&$(1-\frac{\pi^2}6c)_+$\\
$j/\log n\ge\frac6{\pi^2}+\delta$, $\ \delta>0$ fixed&$0$ (concavity holds for large $n$)\\\bottomrule\end{tabular}\caption{The limiting scaled length of the convex part of $I_j$.}\label{t0}\end{table}

The convergence is slow, since the relative errors are of order $1/\log n$. Table~\ref{t1} compares the exact and approximate values for $n=10^6$. In this case $n^2B(n)=5.574$, while $\frac6{\pi^2}\log n=8.399$.
\begin{table}[htbp]\centering\small\begin{tabular}{lcccccc}\toprule
$j$&1&2&3&4&5&6\\\midrule
$s_{n,j}$&0.8067&0.6637&0.5284&0.3951&0.2626&0.1305\\
$1-K_j/\log n$&0.7400&0.6064&0.4817&0.3597&0.2389&0.1187\\\bottomrule\end{tabular}\caption{Scaled lengths of the convex parts for $n=10^6$.}\label{t1}\end{table}

\section{Lobatto nodes: concavity always holds}\label{lobatto}
In this section and the next, $\nu\ge2$, $h=\pi/(2\nu)$, $\theta_p=p\pi/\nu=2ph$, and $P_r,S_r$ are the sums of Section~\ref{prelim} with $M=\nu$. The Lobatto nodes are $x_p=\cos\theta_p$, $0\le p\le\nu$. For $1\le k\le\nu$ let $r_k$ be the polynomial equal to the Lebesgue function on $[x_k,x_{k-1}]$, that is, for $\theta_{k-1}\le\theta\le\theta_k$. Put
\[\cE_k=\sin^2\theta_k\;r_k''(x_k),\qquad\kappa=\cot\theta_k\qquad(1\le k\le\nu-1).\]
\begin{proposition}\label{exactL}
For $1\le k\le\nu-1$, $\ \cE_k=\kappa P_{2k}+S_{2k}-\nu^2-1-2\kappa^2$.
\end{proposition}
\begin{proof}
\emph{Step 1: representation.} The nodal polynomial is $\omega(x)=(1-x^2)U_{\nu-1}(x)=\sin\theta\sin\nu\theta$, $x=\cos\theta$. For $1\le p\le\nu-1$ we have $|\omega'(x_p)|=\nu$, and $|\omega'(\pm1)|=2U_{\nu-1}(1)=2\nu$. So the Lebesgue function is
\begin{equation}\label{LamL}
\Lambda(\theta)=\frac{|\sin\nu\theta|}\nu\;{\sum_{p=0}^\nu}{}''\,\frac{\sin\theta}{|\cos\theta-\cos\theta_p|},
\end{equation}
where $''$ means that the terms $p=0$ and $p=\nu$ are halved. Put
\[c_p(\theta)=\frac{\sin\theta}{\cos\theta_p-\cos\theta}=\frac12\Bigl(\cot\frac{\theta-\theta_p}2+\cot\frac{\theta+\theta_p}2\Bigr).\]
Let $\theta=\theta_k+u$ with $-\frac\pi\nu<u<0$. Then $\cos\theta_p>\cos\theta$ exactly for $p\le k-1$, and $|\sin\nu\theta|=-\sin\nu u$. Hence
\[\Lambda=\frac{\sin\nu u}\nu\,(c_k-R),\qquad R=\sum_{p<k}{}''c_p-\sum_{p>k}{}''c_p .\]

\emph{Step 2: $R(\theta_k)$.} Here $\frac{\theta_k-\theta_p}2=(k-p)h$ and $\frac{\theta_k+\theta_p}2=(k+p)h$. In $2\sum_{p<k}''c_p$ the term $p=0$ gives $\cot kh$, and the terms $1\le p\le k-1$ give $P_{k-1}+P_{2k-1}-P_k$. The total is $P_{2k-1}$. In $-2\sum_{p>k}''c_p$ the terms $k<p<\nu$ give $P_{\nu-k-1}-(P_{\nu+k-1}-P_{2k})$, and $p=\nu$ gives $\frac12\bigl(\cot((\nu-k)h)-\cot((\nu+k)h)\bigr)=\cot((\nu-k)h)$. By Lemma~\ref{refl} $P_{\nu+k-1}=P_{\nu-k}$, so the total is $P_{2k}$. Since $P_{2k}-P_{2k-1}=\cot2kh=\kappa$,
\[R(\theta_k)=\tfrac12(P_{2k-1}+P_{2k})=P_{2k}-\tfrac\kappa2 .\]

\emph{Step 3: $R'(\theta_k)$.} Since $c_p'=-\frac14\bigl(\csc^2\frac{\theta-\theta_p}2+\csc^2\frac{\theta+\theta_p}2\bigr)$, the same enumeration gives
\[-4\sum_{p<k}{}''c_p'=\csc^2kh+S_{k-1}+S_{2k-1}-S_k=S_{2k-1},\]
\[-4\sum_{p>k}{}''c_p'=S_{\nu-k-1}+(S_{\nu+k-1}-S_{2k})+\csc^2((\nu-k)h)=S_{2\nu-1}-S_{2k},\]
where $S_{\nu+k-1}=S_{2\nu-1}-S_{\nu-k}$ was used. So $R'(\theta_k)=-\frac14\bigl(S_{2k-1}+S_{2k}-S_{2\nu-1}\bigr)$.

\emph{Step 4: expansion.} As $u\to0$, $\frac{\sin\nu u}\nu=u-\frac{\nu^2u^3}6+\cdots$, $\cot\frac u2=\frac2u-\frac u6+\cdots$, $\cot\bigl(\theta_k+\frac u2\bigr)=\kappa-\frac{1+\kappa^2}2u+\cdots$. Hence
\[\frac{\sin\nu u}\nu\,c_k=1+\frac\kappa2u-\Bigl(\frac{\nu^2}6+\frac1{12}+\frac{1+\kappa^2}4\Bigr)u^2+\cdots,\qquad\frac{\sin\nu u}\nu R=R(\theta_k)u+R'(\theta_k)u^2+\cdots,\]
and therefore
\[\Lambda'(\theta_k)=\frac\kappa2-R(\theta_k),\qquad\Lambda''(\theta_k)=-\frac{\nu^2}3-\frac16-\frac{1+\kappa^2}2-2R'(\theta_k).\]

\emph{Step 5: change of variable.} Since $\frac d{dx}=-\frac1{\sin\theta}\frac d{d\theta}$, we have $\sin^2\theta\,\frac{d^2}{dx^2}=\frac{d^2}{d\theta^2}-\cot\theta\frac d{d\theta}$. So $\cE_k=\Lambda''(\theta_k)-\kappa\Lambda'(\theta_k)$. By Steps 2--4, with $S_{2k-1}=S_{2k}-(1+\kappa^2)$ and $S_{2\nu-1}=\frac{4\nu^2-1}3$,
\[-2R'(\theta_k)=S_{2k}-\frac{1+\kappa^2}2-\frac{4\nu^2-1}6,\qquad-\kappa\Lambda'(\theta_k)=\kappa P_{2k}-\kappa^2,\]
\[\cE_k=\kappa P_{2k}+S_{2k}-\Bigl(\frac{\nu^2}3+\frac{2\nu^2}3\Bigr)-\frac16+\frac16-(1+\kappa^2)-\kappa^2 .\qedhere\]
\end{proof}

\begin{proof}[Proof of Theorem \ref{B}]
By Lemma~\ref{geom} (there are $\nu+1\ge3$ nodes) it suffices to show that the curvature is negative at both ends of each interval. By symmetry, all these curvatures are, up to positive factors, the $\cE_k$ with $1\le k\le\nu-1$ and the curvature $r_1''(1)$.

\emph{Case 1: $1\le k\le\nu/2$.} Then $0<\theta_k=2kh\le\frac\pi2$ and $\kappa\ge0$. Lemma~\ref{elem} gives $\kappa\le\frac1{2kh}=\frac\nu{\pi k}$, $P_{2k}\le\frac{2\nu}\pi H_{2k}$, $\kappa^2\ge\frac{\nu^2}{\pi^2k^2}-\frac23$, and
\[S_{2k}\le\frac{4\nu^2}{\pi^2}H^{(2)}_{2k}+2k\Bigl(1-\frac4{\pi^2}\Bigr)\le\frac{4\nu^2}{\pi^2}H^{(2)}_{2k}+\Bigl(1-\frac4{\pi^2}\Bigr)\nu .\]
Inserting these in Proposition~\ref{exactL},
\[\cE_k\le\nu^2g(k)+\Bigl(1-\frac4{\pi^2}\Bigr)\nu+\frac13,\qquad g(k)=\frac{2H_{2k}}{\pi^2k}+\frac{4H^{(2)}_{2k}}{\pi^2}-1-\frac2{\pi^2k^2}.\]
The values $g(1),\dots,g(8)$ are, rounded, $-0.3921$, $-0.2626$, $-0.2526$, $-0.2559$, $-0.2613$, $-0.2666$, $-0.2713$, $-0.2754$. For $k\ge9$ we use that $H_{2k}/k$ decreases and $H^{(2)}_{2k}<\frac{\pi^2}6$: $g(k)<\frac{2H_{18}}{9\pi^2}-\frac13<-0.254$. So $g(k)<-0.252$ for all $k$. For $\nu\ge3$,
\[\cE_k\le-0.252\,\nu^2+0.595\,\nu+0.334<0,\]
since the quadratic is $-0.149$ at $\nu=3$ and decreasing from there on. For $\nu=2$ the only case is $k=1$, where $\kappa=0$ and $\cE_1=S_2-5=(2+1)-5=-2$.

\emph{Case 2: $\nu/2<k\le\nu-1$.} Let $k'=\nu-k$ and $\beta=\cot\theta_{k'}>0$, so $\kappa=-\beta$. By Lemma~\ref{refl}, $P_{2k}=P_{2k'-1}\ge0$ and $S_{2k}=\frac{4\nu^2-1}3-S_{2k'-1}$. Also $S_{2k'-1}\ge\csc^2h\ge h^{-2}=\frac{4\nu^2}{\pi^2}$. Therefore
\[\cE_k=-\beta P_{2k'-1}+\frac{4\nu^2-1}3-S_{2k'-1}-\nu^2-1-2\beta^2\le\nu^2\Bigl(\frac13-\frac4{\pi^2}\Bigr)-\frac43<0 .\]

\emph{Case 3: the endpoint $x=1$.} Since $\log|\sin\nu\theta|=\log\sqrt{1-x^2}+\log|U_{\nu-1}(x)|$, differentiation in $x$ gives
\[\sum_{p=0}^\nu{}''\,\frac{\sin\theta}{\cos\theta-\cos\theta_p}=-\nu\cot\nu\theta .\]
For $0<\theta<\theta_1$ only the term $p=0$ is negative. In \eqref{LamL} its sign is changed, which adds $2\cdot\frac12\cdot\frac{\sin\theta}{1-\cos\theta}=\cot\frac\theta2$. So on this interval
\[\Lambda=\frac{\sin\nu\theta\,\cot\frac\theta2}\nu-\cos\nu\theta=\frac1\nu\Bigl(1+2\sum_{p=1}^{\nu-1}\cos p\theta+\cos\nu\theta\Bigr)-\cos\nu\theta ,\]
that is, $r_1=\frac1\nu\bigl(1+2\sum_{p=1}^{\nu-1}T_p\bigr)-\frac{\nu-1}\nu T_\nu$. With $T_p''(1)=\frac{p^2(p^2-1)}3$,
\[r_1''(1)=\frac2{3\nu}\sum_{p=1}^{\nu-1}(p^4-p^2)-\frac{\nu-1}{3\nu}\,\nu^2(\nu^2-1).\]
The standard formulas for sums of squares and fourth powers give
\[\sum_{p=1}^{\nu-1}(p^4-p^2)=\frac{(\nu-2)(\nu-1)\nu(\nu+1)(2\nu-1)}{10},\]
and hence
\begin{align*}
r_1''(1)&=\frac{\nu^2-1}{15}\bigl((2\nu-1)(\nu-2)-5\nu(\nu-1)\bigr)\\
&=-\frac{(\nu^2-1)(3\nu^2-2)}{15}<0\qquad(\nu\ge2).\qedhere
\end{align*}
\end{proof}
\begin{remark}
Brutman \cite[Theorem~2]{brutman84} proved a concavity property of the Lebesgue function of these nodes in the angular variable $\theta$. Concavity in $x$ is a different statement: by Step 5 above, $\sin^2\theta\,\frac{d^2\Lambda}{dx^2}=\Lambda''-\cot\theta\,\Lambda'$, and at the end $\theta_k$ of the interval $(\theta_{k-1},\theta_k)$, $k<\nu/2$, the second term is positive.
\end{remark}

\section{Second kind: a square-root law}\label{second}
The zeros of $U_{\nu-1}$ are $x_p=\cos\theta_p$, $1\le p\le\nu-1$, with $\theta_p$ as before; there are $n=\nu-1$ of them. Let $\nu\ge4$. We use the notation of Section~\ref{lobatto}, where now $r_k$ is the polynomial equal to the Lebesgue function of these nodes for $\theta_{k-1}\le\theta\le\theta_k$, and $\cE_k=\sin^2\theta_k\,r_k''(x_k)$, $2\le k\le\nu-1$.

\begin{proposition}\label{exactU}
For $2\le k\le\nu-1$,
\[\cE_k=\kappa P_{2k}+S_{2k}-\nu^2-1+\kappa^2+(\nu+1-2k)(3\kappa^2+2)-3\kappa\cot h .\]
\end{proposition}
\begin{proof}
Now $\omega=U_{\nu-1}=\frac{\sin\nu\theta}{\sin\theta}$ and $|\omega'(x_p)|=\frac\nu{\sin^2\theta_p}$. So the Lebesgue function is
\[\Lambda_U(\theta)=\frac{|\sin\nu\theta|}{\nu\sin\theta}\sum_{p=1}^{\nu-1}\frac{\sin^2\theta_p}{|\cos\theta-\cos\theta_p|}.\]

\emph{Step 1: comparison with the Lobatto function.} Insert $\sin^2\theta_p=\sin^2\theta+(\cos\theta-\cos\theta_p)(\cos\theta+\cos\theta_p)$. The first part gives the terms $1\le p\le\nu-1$ of \eqref{LamL}. The two missing terms there are $\frac12\frac{\sin\theta}{1-\cos\theta}+\frac12\frac{\sin\theta}{1+\cos\theta}=\frac1{\sin\theta}$. So
\[\Lambda_U-\Lambda=\frac{|\sin\nu\theta|}{\nu\sin\theta}\Bigl(\sum_{p=1}^{\nu-1}\operatorname{sgn}(\cos\theta-\cos\theta_p)(\cos\theta+\cos\theta_p)-1\Bigr).\]

\emph{Step 2: the sum.} For $\theta_{k-1}<\theta<\theta_k$ the sign is $-1$ for $p\le k-1$ and $+1$ for $p\ge k$. There are $k-1$ terms of the first kind and $\nu-k$ of the second, and $\sum_{p=1}^{\nu-1}\cos\theta_p=0$. So the sum is $(\nu+1-2k)\cos\theta-2\sum_{p=1}^{k-1}\cos\theta_p$. Moreover
\[2\sum_{p=1}^{k-1}\cos2ph=\frac{\sin((2k-1)h)}{\sin h}-1=\sin\theta_k\cot h-\cos\theta_k-1 .\]
With $\theta=\theta_k+u$ and $|\sin\nu\theta|=-\sin\nu u$ we get
\[\Lambda_U-\Lambda=-\frac{\sin\nu u}\nu\,W(\theta),\qquad W(\theta)=(\nu+1-2k)\cot\theta-\frac{\sin\theta_k\cot h-\cos\theta_k}{\sin\theta}.\]

\emph{Step 3: contribution to the curvature.} The first and second derivatives of $-\frac{\sin\nu u}\nu W$ at $u=0$ are $-W(\theta_k)$ and $-2W'(\theta_k)$. So $\cE_k$ exceeds the Lobatto value by $\kappa W(\theta_k)-2W'(\theta_k)$. Here
\[W(\theta_k)=(\nu+1-2k)\kappa-\cot h+\kappa,\qquad W'(\theta_k)=-(\nu+1-2k)(1+\kappa^2)+\kappa\cot h-\kappa^2,\]
and hence
\[\kappa W(\theta_k)-2W'(\theta_k)=(\nu+1-2k)(3\kappa^2+2)-3\kappa\cot h+3\kappa^2 .\]
Adding this to Proposition~\ref{exactL} proves the claim.
\end{proof}

Put
\begin{equation}\label{nustar}
\nu_k^*=\frac{\pi^2k^2}3-\frac43k^2H^{(2)}_{2k}+4k-\frac43-\frac23kH_{2k}.
\end{equation}
From $H^{(2)}_{2k}=\frac{\pi^2}6-\frac1{2k}+\frac1{8k^2}+O(k^{-3})$,
\begin{equation}\label{nustar2}
\nu_k^*=\frac{\pi^2}9k^2-\frac23kH_{2k}+\frac{14}3k-\frac32+O\Bigl(\frac1k\Bigr).
\end{equation}

\begin{theorem}\label{secondthm}
\begin{enumerate}
\item[(i)] For $2\le k\le2\sqrt\nu$,
\[\frac{\pi^2k^2}{3\nu^2}\,\cE_k=\nu-\nu_k^*+O\Bigl(\frac{k^3\log k}{\nu^2}\Bigr).\]
\item[(ii)] For all sufficiently large $\nu$, $\cE_k<0$ whenever $2\sqrt\nu\le k\le\nu-1$.
\item[(iii)] There are $\varepsilon_k=O\bigl(\frac{\log k}k\bigr)$ such that for all large $k$ and all $\nu>k$ with $|\nu-\nu_k^*|>\varepsilon_k$, $\cE_k>0$ if and only if $\nu>\nu_k^*$.
\end{enumerate}
\end{theorem}
\begin{proof}
(i) We may assume that $\nu$ is so large that $\theta_k=2kh=\frac{\pi k}\nu\le1$. Write $\theta=\theta_k$. Lemma~\ref{elem} gives
\[\kappa=\frac1\theta+O(\theta)=\frac\nu{\pi k}+O\Bigl(\frac k\nu\Bigr),\qquad P_{2k}=\frac{2\nu}\pi H_{2k}+O\Bigl(\frac{k^2}\nu\Bigr),\qquad S_{2k}=\frac{4\nu^2}{\pi^2}H^{(2)}_{2k}+O(k),\]
$\cot h=\frac{2\nu}\pi+O(\frac1\nu)$, and, since $\cot^2t=t^{-2}-\frac23+O(t^2)$, $\kappa^2=\frac{\nu^2}{\pi^2k^2}-\frac23+O\bigl(\frac{k^2}{\nu^2}\bigr)$. We divide each term of Proposition~\ref{exactU} by $\nu^2$:
\begin{align*}
\frac{\kappa P_{2k}}{\nu^2}&=\frac{2H_{2k}}{\pi^2k}+O\Bigl(\frac{k\log k}{\nu^2}\Bigr),\qquad
\frac{S_{2k}}{\nu^2}=\frac4{\pi^2}H^{(2)}_{2k}+O\Bigl(\frac k{\nu^2}\Bigr),\\
\frac{-\nu^2-1+\kappa^2}{\nu^2}&=-1+\frac1{\pi^2k^2}+O\Bigl(\frac1{\nu^2}\Bigr),\qquad
\frac{-3\kappa\cot h}{\nu^2}=-\frac6{\pi^2k}+O\Bigl(\frac k{\nu^2}\Bigr),\\
\frac{(\nu+1-2k)(3\kappa^2+2)}{\nu^2}&=\frac{3(\nu+1-2k)}{\pi^2k^2}+O\Bigl(\frac{k^2}{\nu^3}\Bigr).
\end{align*}
In the last line the constant $-2$ coming from $3\kappa^2$ cancels the $+2$. As $k^2\le4\nu$, the error there is $O(\nu^{-2})$. Adding up,
\[\frac{\cE_k}{\nu^2}=\frac{3\nu}{\pi^2k^2}+\frac{4-6k}{\pi^2k^2}-\frac6{\pi^2k}+\frac{2H_{2k}}{\pi^2k}+\frac4{\pi^2}H^{(2)}_{2k}-1+O\Bigl(\frac{k\log k}{\nu^2}\Bigr).\]
Multiplication by $\frac{\pi^2k^2}3$ gives (i).

(ii) \emph{Case $2\sqrt\nu\le k\le\nu/2$.} Then $\kappa\ge0$, and we drop $-3\kappa\cot h\le0$. As in Case 1 of the proof of Theorem~\ref{B}, $\kappa\le\frac\nu{\pi k}$, $\kappa P_{2k}\le\frac{2\nu^2H_{2k}}{\pi^2k}$ and $S_{2k}\le\frac{2\nu^2}3+\nu$. Moreover $0<\nu+1-2k\le\nu$. So
\[\frac{\cE_k}{\nu^2}\le-\frac13+\frac{3\nu}{\pi^2k^2}+\frac{2H_{2k}}{\pi^2k}+\frac1{\pi^2k^2}+\frac3\nu .\]
Since $k^2\ge4\nu$, the second term is at most $\frac3{4\pi^2}<0.08$, and the last three tend to $0$ as $\nu\to\infty$, uniformly in $k$.

\emph{Case $\nu/2<k\le\nu-1$.} With $k'=\nu-k$ and $\beta=\cot\theta_{k'}=-\kappa>0$ as before, and $P_{2k}\ge0$,
\[\cE_k\le\frac{\nu^2}3-S_{2k'-1}+\beta^2+3\beta\cot h-(\nu-1-2k')(3\beta^2+2),\]
where $\nu-1-2k'\ge0$ because $k'<\nu/2$. Also $\beta\le\frac\nu{\pi k'}$ and $\cot h\le\frac{2\nu}\pi$, so
\[\beta^2+3\beta\cot h\le\frac{\nu^2}{\pi^2}\Bigl(\frac1{k'^2}+\frac6{k'}\Bigr).\]
If $k'\ge8$, this is less than $0.08\,\nu^2$, while $S_{2k'-1}\ge S_3\ge\frac{4\nu^2}{\pi^2}\bigl(1+\frac14+\frac19\bigr)>0.55\,\nu^2$; so $\cE_k<(0.334-0.55+0.08)\nu^2<0$. If $k'\le7$, then $\beta\ge c_0\nu$ with an absolute $c_0>0$ for large $\nu$, so the last term is at most $-c_0^2\nu^3$ for large $\nu$, while all the others are $O(\nu^2)$. So again $\cE_k<0$ for large $\nu$.

(iii) Let $k$ be large; then $\nu>k$ is large as well. If $\nu\le\frac{k^2}4$, then $k\ge2\sqrt\nu$ and $\cE_k<0$ by (ii); and $\nu<\nu_k^*$ by \eqref{nustar2}, since $\frac{\pi^2}9>\frac14$. If $\nu>\frac{k^2}4$, then (i) applies, with an error $O\bigl(\frac{\log k}k\bigr)$. So $\cE_k$ has the sign of $\nu-\nu_k^*$ whenever $|\nu-\nu_k^*|$ exceeds this error.
\end{proof}

\begin{proof}[Proof of Theorem \ref{C}]
The intervals between adjacent nodes correspond to $[\theta_{k-1},\theta_k]$, $2\le k\le\nu-1$. The curvature at the end $\theta_k$ has the sign of $\cE_k$. By symmetry, the curvature at the end $\theta_{k-1}$ has the sign of $\cE_{\nu-k+1}$.

Let $\nu$ be large. By (ii) of Theorem~\ref{secondthm}, only $k<2\sqrt\nu$ can give $\cE_k>0$. By \eqref{nustar2} $\nu_{k+1}^*-\nu_k^*\to\infty$. So by (i) the set of $k\ge2$ with $\cE_k>0$ is an initial segment $2\le k\le k_{\max}$: for bounded $k$ positivity is clear from (i) as $\nu\to\infty$, and for large $k$ at most one $\nu_k^*$ lies within distance $1$ of $\nu$. Since $\nu^*_{k+1}-\nu^*_k=O(k)$, we have $\nu^*_{k_{\max}}=\nu+O(k_{\max})$.

Write $k=k_{\max}$. As $H_{2k}=\log k+O(1)$, \eqref{nustar2} gives
\[\nu=\frac{\pi^2}9k^2-\frac23k\log k+O(k).\]
In particular $k=\frac3\pi\sqrt\nu\,\bigl(1+O(\frac{\log\nu}{\sqrt\nu})\bigr)$ and $\log k=\frac12\log\nu+O(1)$. Solving for $k^2$ and taking square roots,
\[k=\frac3\pi\sqrt\nu\,\Bigl(1+\frac{2k\log k}{3\nu}+O\Bigl(\frac k\nu\Bigr)\Bigr)^{1/2}=\frac3\pi\sqrt\nu+\frac{k\log k}{\pi\sqrt\nu}+O(1)=\frac3\pi\sqrt\nu+\frac3{\pi^2}\log k+O(1),\]
so that
\begin{equation}\label{kmax}
k_{\max}=\frac3\pi\sqrt\nu+\frac3{2\pi^2}\log\nu+O(1).
\end{equation}

For each such interval the other end corresponds to the index $\nu-k+1\ge2\sqrt\nu$, where the curvature is negative by (ii). So by Lemma~\ref{geom} concavity fails there with exactly one inflection point. The reflected intervals at the other end of the node set behave in the same way, and on all remaining intervals both curvatures are nonpositive. The number of intervals on which concavity fails is therefore $2(k_{\max}-1)$. Since $\nu=n+1$, replacing $\nu$ by $n$ in \eqref{kmax} changes only the $O(1)$ term, and the theorem follows.
\end{proof}

\section{Extended Chebyshev nodes and optimal nodes}\label{optimal}
An affine change of variable carries the Lebesgue function of one node set to that of its image. It preserves the sign of the second derivative on each interval, and hence concavity and the number of inflection points. The \emph{extended Chebyshev nodes} $\cos\frac{(2k-1)\pi}{2n}\big/\cos\frac\pi{2n}$, which include $\pm1$ and are nearly optimal \cite{brutman97}, arise from the nodes of the first kind by the scaling $x\mapsto\rho_nx$ with
\[\rho_n=\sec\frac\pi{2n}=1+\frac{\pi^2}{8n^2}+O(n^{-4}).\]
So parts (a), (b) and (c) of Theorem~\ref{A} and the thresholds of Section~\ref{count} hold for them without change. In particular, concavity holds on all intervals if and only if $n\le36$.

Lengths are multiplied by $\rho_n$. The lengths of the convex parts for finite $n$ are therefore not the same, but their relative change is $O(n^{-2})$, so part (d) of Theorem~\ref{A}, Theorem~\ref{profile}, Corollary~\ref{length} and the second limit in Theorem~\ref{fixed} remain valid. The first limit in Theorem~\ref{fixed} concerns the distance to the point $1$, which is not preserved by the scaling; for the extended nodes it becomes $\frac{z_j^2}2-\frac{\pi^2}8$.

The \emph{optimal nodes} minimize $\max_{[-1,1]}\lambda_n$. By the theorems of Kilgore \cite{kilgore} and de Boor and Pinkus \cite{dbp}, if $\pm1$ are taken as nodes, they are characterized by the equality of all local maxima of $\lambda_n$. The authors of \cite[Section~4]{bds} asked whether convexity occurs for them. We computed these nodes by Newton's method. Table~\ref{t2} shows $n^{-4}p_1''(x_2)$, the scaled curvature at the inner end of the outermost interval.
\begin{table}[htbp]\centering\begin{tabular}{lccccc}\toprule
$n$&36&38&39&40&60\\\midrule
$n^{-4}p_1''(x_2)$&$-4.78\cdot10^{-4}$&$-1.41\cdot10^{-4}$&$+2.06\cdot10^{-5}$&$+1.78\cdot10^{-4}$&$+2.68\cdot10^{-3}$\\\bottomrule\end{tabular}\caption{Scaled endpoint curvature for the optimal nodes.}\label{t2}\end{table}
The values for $n=38,39,40$ were confirmed with 50 digits. In the computed range $5\le n\le140$, concavity fails exactly when $n\ge39$, and then only on the two outermost intervals. This is numerical evidence and not a proof.

\section{Numerical checks and open questions}\label{numerics}
All computations use the exact formulas \eqref{reflected} and Propositions~\ref{exactL} and \ref{exactU}. These were checked against direct evaluation of the second derivatives from the definition for small numbers of nodes.

\emph{First kind.} In 128-bit interval arithmetic all signs of $D(n-j)$ were determined for $3\le n\le3000$. For each $n$ the positive values are exactly those with $j\le J(n)$; $J(n)$ never decreases, and it increases at $n=37$, $231$ and $1288$. In terms of the polynomial degree $n-1$ these are the values $36$, $230$, $1287$ found in \cite{bds}. They agree with $\lceil E_j\rceil$, where $E_1=36.298\ldots$, $E_2=230.002\ldots$, $E_3=1287.229\ldots$.

\emph{Second kind.} The $m$th interval from the end corresponds to $k=m+1$, and the polynomial degree is $\nu-2$. The signs given by Proposition~\ref{exactU}, again in interval arithmetic, reproduce all twenty degrees tabulated in \cite{bds}, from $8$ for $m=1$ to $518$ for $m=20$; see Table~\ref{t3}.
\begin{table}[htbp]\centering\small\begin{tabular}{r|rrrrrrrrrr}\toprule
$m$&1&2&3&4&5&6&7&8&9&10\\ degree&8&16&26&38&52&68&86&107&129&154\\\midrule
$m$&11&12&13&14&15&16&17&18&19&20\\ degree&181&210&241&274&309&347&386&428&472&518\\\bottomrule\end{tabular}\caption{Second kind: the smallest degree at which concavity fails on the $m$th interval.}\label{t3}\end{table}
All of these equal $\lceil\nu_{m+1}^*\rceil-2$. This rule is not exact in general. When the signs at the integers near $\nu_{m+1}^*$ are examined for $m\le200$, it fails, by one, for ten values of $m$. The first is $m=33$, where $\nu_{34}^*-2=1313.971\ldots$ and the threshold is $1315$.

\emph{Open questions.} (1) Is $n_j=\lceil E_j\rceil$ for every $j$? By Theorem~\ref{thresholds} this could fail for large $j$ only if $E_j$ is within $O(j^3/E_j)$ of an integer. (2) Prove that concavity fails for the optimal nodes, and determine on how many intervals. (3) For which node systems does Neuman's claim hold? The Lobatto nodes show that this class contains natural examples for every $n$.

\section*{Programs}
The programs used for the numerical checks, the tables and the figures can be downloaded from the arXiv page of this paper, arXiv:2612.40222, under ``Ancillary files.'' The interval-arithmetic computation used in the proof of Theorem~\ref{37} is carried out by \texttt{verify\_lebesgue.py}.

\section*{Acknowledgments}
Lev Brutman posed the question, supervised the thesis in which this work began, and urged the author to publish it. He died in 2001. George M.\ Phillips (d.\ 2022), a friend of Lev Brutman, also encouraged the author to write this paper. The author remembers both with gratitude.

\section*{Use of artificial intelligence}
During the preparation of this paper the author used Claude (Anthropic) for
assistance with exposition, creating figures, \LaTeX\ editing and performing computations. The
author reviewed and edited all content and takes full responsibility for the
publication.

\bigskip\noindent\small Anatoly Eydelzon\\ The University of Texas at Dallas\\ 800 West Campbell Road, Richardson, TX 75080, USA
\end{document}